\documentclass[12pt,letterpaper]{amsart}
\usepackage{mathrsfs,latexsym,url,setspace}
\usepackage[tmargin=1.35in,bmargin=1.2in,rmargin=1in,lmargin=1in]{geometry}
\usepackage[breaklinks=true]{hyperref}
\usepackage{tikz-cd}
\newtheorem{theorem}{Theorem}

\newtheorem*{theorem*}{Theorem*}
\newtheorem{proposition}{Proposition}
\newtheorem{lemma}{Lemma}
\newtheorem{lemmaA}{Lemma}

\theoremstyle{remark}
\newtheorem{remark}{Remark}

\begin{document}

\title[Sobolev regularity of weighted Bergman projections]{Sobolev regularity of weighted Bergman projections with exponential weights}

\author{\v{Z}eljko \v{C}u\v{c}kovi\'c}
\address[\v{Z}eljko \v{C}u\v{c}kovi\'c]{University of Toledo, 
Department of Mathematics \& Statistics, Toledo, OH 43606, USA}
\email{Zeljko.Cuckovic@utoledo.edu}

\author{Hamza Elsennary}
\address[Hamza Elsennary]{University of Toledo, 
	Department of Mathematics \& Statistics, Toledo, OH 43606, USA}
\email{hamza.elsennary@rockets.utoledo.edu}

\date{\today}

\begin{abstract}
In this paper we study Sobolev regularity of weighted Bergman projections on the open unit ball $\mathbb{B}_n$ in $\mathbb{C}^n$ and the punctured unit disk $\mathbb{D}^\ast$. We consider classes of exponential weights that have not been studied before and they go to 0 faster than Dostani\'{c}'s weights near the boundary.  Our first result proves the Sobolev regularity of the weighted Bergman projection for weights that are not smooth on $\mathbb{B}^n$. On the other hand, in the second result, we work with weights that are vanishing at the origin. This means we have to work with the Bergman space over the punctured unit disk $\mathbb{D}^\ast$. In this case, we again show that the weighted Bergman projection is Sobolev regular. The key component in proving both results is the use of the Laplace method to study the asymptotic behavior of the weighted norms of monomials. 
\end{abstract}

\maketitle

\section{Introduction}

Let $\Omega$ be a domain in $\mathbb{C}^n$ and $\lambda(z)$ be a positive continuous weight function on $\Omega$. Let $L^2(\Omega, \lambda)$ denote the space of square-integrable functions on $\Omega$ with respect to the measure $\lambda(z)dV(z)$, where $dV(z)$ is the usual Lebesgue volume measure. $L^2(\Omega, \lambda)$ is a Hilbert space when equipped with the inner product
\begin{align*}
\langle f,g \rangle_\Omega =\int_\Omega f(z) \overline{g(z)}\lambda(z)dV(z), \quad f,g\in L^2(\Omega, \lambda).
\end{align*}
We also define
\begin{align*}
\|f\|_\lambda^2=\langle f,f \rangle_\Omega, \qquad f\in L^2(\Omega, \lambda).  
\end{align*}

The weighted Bergman space $L_a^2(\Omega,\lambda)$ consists of functions in $L^2(\Omega,\lambda)$ that are holomorphic on $\Omega$. Since $\lambda$ is a positive continuous weight, $L_a^2(\Omega,\lambda)$ is a closed subspace of $L^2(\Omega,\lambda)$ (see \cite{PW90}). The weighted Bergman projection $P_{\Omega,\lambda}$ is the orthogonal projection from $L^2(\Omega,\lambda)$ to $L_a^2(\Omega,\lambda)$. This projection is an integral operator with the weighted Bergman kernel $B_{\lambda}(z, w)$:

$$P_{\Omega,\lambda} f(z) = \int_{\Omega} B_{\lambda}(z, w)f(w)\lambda(w)dV(w)$$
for $f \in L^2(\Omega,\lambda)$.

When $\lambda(z) = 1$ for all $z\in \Omega$, the corresponding Bergman projection is the ordinary unweighted Bergman projection.

It has been of great interest to know when $P_{\Omega,\lambda}$ has a bounded extension to $L^p(\Omega,\lambda)$.  This question of $L^p$ regularity of Bergman projections has been studied extensively in many settings by many authors in the last several decades. For the unweighted case, we mention papers by Zaharjuta-Judovi\v c \cite{ZJ64} for the unit disk $\mathbb{D}$, Phong-Stein \cite{PS77} for strongly pseudoconvex domains, McNeal \cite{McN94} for smoothly bounded convex domains of finite type in $\mathbb{C}^n$ and for smoothly bounded pseudoconvex domains of finite type in $\mathbb{C}^2$. In all these cases $P_{\Omega}$ is bounded for all $p\in (1, \infty)$. The same interval was obtained by Forelli-Rudin \cite{FR74} for the weighted Bergman projection on $\mathbb{D}$ with standard radial weight  $\lambda(z) = (1 - |z|)^\alpha$ with $\alpha > -1$.

As for $L^p$ irregularity of the Bergman projection, we mention papers by Barrett \cite{B84}, Krantz-Peloso \cite{KP08}, Barrett-\c{S}ahuto\u{g}lu \cite{BarrettSahutoglu2012}, Chakrabarty-Zeytuncu \cite{CZ16}, and Chen \cite{Ch17}. 

In 2004, Dostani\'{c} \cite{Dos04} proved a surprising result that for an exponentially decaying weight at the boundary, the weighted Bergman projection on the disk is bounded if and only if $p = 2.$  His weight is radial and of the form $\lambda(r)=(1-r^2)^A \exp(-\frac{B}{(1-r^2)^\alpha})$, where $A\geq0$, $B>0$, and $0<\alpha\leq1$. Dostani\'{c}'s result generated a lot of interest in these types of weights, for example Zeytuncu \cite{Z13-1}, Constantin-Pel\'aez \cite{CP15} the first author-Zeytuncu \cite{CuckovicZeytuncu2016}, Bonet-Lusky-Taskinen \cite{BLT21}, and Cao-Deng-Fu \cite{CDF23}.

Recall that, for a nonnegative integer $k\in\mathbb{N}_0$, the weighted Sobolev space $W^{k,2}(\Omega,\lambda)$ is the space of all functions $f\in C^k(\Omega)$ such that 
\begin{align*}
\|f\|^2_{W^{k,2},\lambda}=\sum_{|\beta+\gamma|\leq k}\int_{\Omega}\left|\frac{\partial^{\beta+\gamma}}{\partial^\beta z\partial^\gamma\overline{z}}f(z)\right|^2\lambda(w)dV(w)<\infty.
\end{align*}

We are interested in the Sobolev regularity of the exponentially weighted Bergman projections on the open unit ball $\mathbb{B}_n$.  There are many positive results about the Sobolev regularity of $P_{\Omega},$ like Boas-Straube \cite{BS91}, McNeal-Stein \cite{McNS94}, Charpentier-Dupain \cite{CD06}, Zeytuncu \cite{Z13-2}, Charpentier-Dupain-Mounkaila \cite{CDM14}, and Zeytuncu \cite{Z17}, but also results proving irregularity by Barrett \cite{B92}, Berndtsson-Charpentier \cite{BC00}, Barrett-\c{S}ahuto\u{g}lu \cite{BarrettSahutoglu2012}, and Edholm-McNeal \cite{EMcN20}.

For our work, especially influential is Boas' work \cite{Boas1984} for Bergman projections on smooth bounded pseudoconvex complete Reinhardt domains in $\mathbb{C}^n$ and Zeytuncu's work \cite{Z13-2} in which he proved Sobolev regularity of the weighted Bergman projection on the unit disk under the assumptions that the exponential weights are \textit{smooth} and \textit{non-vanishing}.

In this paper, we study Sobolev regularity of weighted Bergman projections on the open unit ball $\mathbb{B}_n$ in $\mathbb{C}^n$, with a broader class of weights that have not been studied in the literature before and they go to 0 faster than Dostani\'{c}'s weights near the boundary. In Theorem 1, we obtain Sobolev regularity of the weighted Bergman projection for exponential-type weights that are not smooth on $\mathbb{B}_n$. On the other hand, in Theorem 2, we work with weights that are vanishing at the origin. Since these weights vanish exponentially at the origin, all monomials with negative powers should also belong to the corresponding Bergman space. This means we have to work with the Bergman space over the punctured unit disk $\mathbb{D}^\ast$. The key component of our analysis is finding the asymptotic behavior of the weighted norms of the monomials $z^\gamma$ as $|\gamma|\rightarrow\infty$. Even though, for negative powers of $z$, the weighted norm grows to infinity very fast, we are still able to show the corresponding Bergman projection on the Bergman space over $\mathbb{D}^*$ is Sobolev regular.\\

\textbf{Acknowledgment} We would like to thank S\"{o}nmez \c{S}ahuto\u{g}lu for several comments that helped improve the paper.

\section{The Laplace Method}

The proofs of our main results depend significantly on the Laplace method to study the asymptotic behavior of the integral $I(s)=\int_0^1 r^s\lambda(r)dr$ as $s\rightarrow \infty$ for various types of weights $\lambda$.

The Laplace method \cite[pp. 55-56]{W01} basically says that if
\begin{align*}
I(s)=\int_{a}^{b}h(t)e^{s\varphi(t)}dt,
\end{align*}
where $h(t)$ and $\varphi(t)$ are continuous functions defined on the finite or infinite interval $[a,b]$, and $\varphi(t)$ has its maximum value only at the point $\xi$ in $(a,b)$ where $\varphi'(\xi)=0$ and $\varphi''(\xi)<0$, then
\begin{align*}
I(s)\sim h(\xi)e^{s\varphi(\xi)}\sqrt{\frac{-2\pi}{s\varphi''(\xi)}} \qquad \text{as $s\rightarrow \infty$}.
\end{align*}

The following generalization of the Laplace method is essentially Theorem 4 in \cite[p. 21]{E61}.
\begin{lemmaA}\label{laplace1}

Let $(a,b)$ be a finite or infinite interval, and let $h(t)$ be a continuous function on $(a,b)$. Also, assume that $\varphi(t,s)$ is a function whose first two derivatives in $t$ are continuous on $(a,b)$. Moreover, assume that $h(t)e^{\varphi(t,s)}$ has a unique maximum $t_0$ in $(a,b)$ and $\varphi''(t_0,s)\rightarrow-\infty$ as $t_0\rightarrow\infty$. Then
\begin{align*}
I(s)=\int_{a}^{b}h(t)e^{\varphi(t,s)}dt\sim h(t_0)e^{\varphi(t_0,s)}\sqrt{\frac{-2\pi}{\varphi''(t_0,s)}} \qquad \text{as $s\rightarrow \infty$}.
\end{align*}
\end{lemmaA}

\section{Non-Smooth Weights}
In this section, we introduce the following family of continuous weights on $\mathbb{B}_n$ that are not smooth at the origin:

\begin{align*}
\lambda_m(z)=\lambda_m(r)=e^{\frac{-1}{(-\log r)^m}}, \quad 0<r<1,  \qquad \lambda_m(0)=1, \qquad m\in\mathbb{N},
\end{align*}
where $r=|z|$.

To see the non-smoothness in dimension $n=1$, we have that $\lambda_m'(r)=\frac{-me^{\frac{-1}{(-\log r)^m}}}{r\left(-\log r\right)^{m+1}}$ and $r(-\log r)^{m+1} \rightarrow0$ as $r\rightarrow 0$ for every $m\in\mathbb{N}$.
\\

The following lemma appeared in \cite[Lemma 21]{CZ16} and it was proven using the holomorphic integration by parts by Boas (\cite[Lemma 6.1]{Boas1984}). We will need it in proving Theorem \ref{thm1}.

\begin{lemmaA}\label{lemma2}
Let $\lambda$ be an exponentially decaying positive weight on $\mathbb{B}_n$. Then for each multi-index $\beta\in\mathbb{N}^n$ there exists a constant $C_\beta$ such that
\begin{align*}
\left|\left\langle \frac{\partial^\beta}{\partial z^\beta}h,f\right\rangle_\lambda\right|\leq C_\beta\|h\|_\lambda\|f\|_{W^{|\beta|,2},\lambda}
\end{align*}
for all $f\in W^{|\beta|,2}
(\mathbb{B}_n,\lambda)$ and all holomorphic polynomials $h$.
\end{lemmaA}

The study of the Sobolev regularity of a weighted Bergman projection that corresponds to a positive continuous weight $\lambda(r)$ on the unit ball $\mathbb{B}_n$ often boils down to the study of the asymptotic behavior of

\begin{align}\label{monomials_norm}
\|z^\gamma\|_\lambda^2=\langle z^\gamma,z^\gamma \rangle_\lambda&=\frac{2n!\gamma!}{(n-1+|\gamma|)!}\int_0^1 r^{2|\gamma|+2n-1}\lambda(r) dr
\end{align}
as $|\gamma|\rightarrow\infty$. In particular, we will be interested in studying the asymptotic behavior of the integral $\int_0^1 r^s \lambda(r)dr$ as $s\rightarrow\infty$. We observe that
\begin{align*}
I(s)&=\int_0^1 r^s \lambda(r)dr>\int_{1/e}^1 r^s \lambda(r)dr>e^{-s}\int_{1/e}^1\lambda(r)dr=C e^{-s}, 
\end{align*}
where $C=\int_{1/e}^1\lambda(r)dr$.

This tells us that $I(s)$ cannot go to zero faster (or at an equal rate) than $e^{-s}$, and therefore two natural questions arise: are there positive continuous weights so that the corresponding decay of $I(s)$ is as close to $e^{-s}$ as we wish? And if such weights exist, are the corresponding weighted Bergman projections Sobolev regular? 

It turns out that the answer to both of these questions is yes, as our first result shows.

\begin{theorem}\label{thm1}
Consider the family of weights $\lambda_m(r)=e^{\frac{-1}{(-\log r)^m}}$, where $0<r<1$, $m\in\mathbb{N}$. Then
\begin{align*}
I(s)=\int_0^1 r^s \lambda_m(r)dr\sim\sqrt{\frac{2\pi}{\alpha}}\frac{e^{-\beta(s+1)^{m/(m+1)}}}{(s+1)^{(m+2)/2(m+1)}} \qquad \text{as $s\rightarrow\infty$},
\end{align*}
where $\alpha=\frac{m(m+1)}{\sqrt[m+1]{m^{m+2}}}$ and $\beta=\sqrt[m+1]{m}+\frac{1}{\sqrt[m+1]{m^m}}$.
Furthermore, $P_{\mathbb{B}^n,\lambda_m}$ maps  $W^{k,2}(\mathbb{B}_n,\lambda_m)$ boundedly into $W^{k,2}(\mathbb{B}_n,\lambda_m)$ for all $k\in\mathbb{N}_0$.
\end{theorem}

\begin{proof}
We fix $m\in\mathbb{N}$ and write $\lambda$ instead of 
$\lambda_m$. We have 
\begin{align*}
I(s)=\int_0^1 r^s e^{\frac{-1}{(-\log r)^m}}dr.
\end{align*}
Using the substitution $r=e^{-x}$, we get
\begin{align*}
I(s)=\int_0^\infty e^{-(s+1)x-\frac{1}{x^m}}dx
\end{align*}
Now, consider the integral
\begin{align*}
H(k)=\int_0^\infty e^{k\big(-t-\frac{1}{t^m}\big)}dt, \qquad k\in\mathbb{N}.
\end{align*}
For the function $h(t)=-t-\frac{1}{t^m}$ defined on $(0,\infty)$, we have that
$h'(t)=-1+\frac{m}{t^{m+1}}$ and $h''(t)=\frac{-m(m+1)}{t^{m+2}}$. So, $h'(t)=0$ only at $t=\sqrt[m+1]{m}$ and $h''(\sqrt[m+1]{m})=\frac{-m(m+1)}{\sqrt[m+1]{m^{m+2}}}<0$. That is, $h(t)$ attains its maximum only at $t=\sqrt[m+1]{m}$. Therefore, by the Laplace method, we have
\begin{align*}
H(k)\sim\sqrt{\frac{2\pi}{\alpha k}}e^{-\beta k} \qquad \text{as $k\rightarrow \infty$},
\end{align*}
where $\alpha=\frac{m(m+1)}{\sqrt[m+1]{m^{m+2}}}$ and $\beta=\sqrt[m+1]{m}+\frac{1}{\sqrt[m+1]{m^m}}$.\\

Recall that 
\begin{align*}
I(s)=\int_0^\infty e^{-(s+1)x-\frac{1}{x^m}}dx.
\end{align*}
So, by using the substitution $x=\frac{t}{\sqrt[m+1]{s+1}}$, $I(s)$ can be rewritten as
\begin{align*}
I(s)=\frac{1}{\sqrt[m+1]{s+1}}\int_0^\infty e^{(s+1)^{m/(m+1)}\big(-t-\frac{1}{t^m}\big)}dt=\frac{1}{\sqrt[m+1]{s+1}}H\big((s+1)^{m/(m+1)}\big).
\end{align*}
Thus, we have
\begin{align*}
I(s)\sim\sqrt{\frac{2\pi}{\alpha}}\frac{e^{-\beta(s+1)^{m/(m+1)}}}{(s+1)^{(m+2)/2(m+1)}} \qquad \text{as $s\rightarrow\infty$}.
\end{align*}
This proves the first assertion in the theorem.

Now, using \eqref{monomials_norm}, we have
\begin{align*}
\|z^\ell\|_{\lambda}^2&
=\frac{2n!\ell!}{(n-1+|\ell|)!}\;I(2|\ell|+2n-1).
\end{align*}

This shows that there exists a constant $C>0$ such that
\begin{align*}
\frac{1}{C}\frac{e^{-\beta(2|\ell|+2n)^{m/(m+1)}}}{(2|\ell|+2n)^{(m+2)/2(m+1)}}\frac{2n!\ell!}{(n-1+|\ell|)!}\leq \|z^\ell\|_\lambda^2\leq C\frac{e^{-\beta(2|\ell|+2n)^{m/(m+1)}}}{(2|\ell|+2n)^{(m+2)/2(m+1)}}\frac{2n!\ell!}{(n-1+|\ell|)!}
\end{align*}
for all $\ell\in\mathbb{N}_0^n$.

Now we fix $\eta\in\mathbb{N}_0^n$ and the preceding inequalities imply the following asymptotic behavior

\begin{align*}
\left(\frac{\|z^\gamma\|_\lambda \|z^{\gamma+2\eta}\|_\lambda}{\|z^{\gamma+\eta}\|_\lambda^2}\right)^2
&\sim e^{-\beta\big[(2|\gamma|+2n)^{m/(m+1)}+(2|\gamma|+4|\eta|+2n)^{m/(m+1)}-2(2|\gamma|+2|\eta|+2n)^{m/(m+1)}\big]}\\
&\quad \times\left(\frac{(2|\gamma|+2n)(2|\gamma|+4|\eta|+2n)}{(2|\gamma|+2|\eta|+2n)^2}\right)^{-(m+2)/2(m+1)}\\
&\quad \times \frac{\gamma!(\gamma+2\eta)!(n-1+|\gamma|+|\eta|)!(n-1+|\gamma|+|\eta|)!}{(\gamma+\eta)!(\gamma+\eta)!(n-1+|\gamma|)!(n-1+|\gamma|+2|\eta|)!} \qquad \text{as $|\gamma|\rightarrow\infty$}.
\end{align*}
We claim that the quantity on the right hand side is uniformly bounded in $\gamma$. To see that, note that
\begin{align*}
\frac{(2|\gamma|+2|\eta|+2n)^2}
{(2|\gamma|+2n)(2|\gamma|+4|\eta|+2n)}=\frac{2|\gamma|+2|\eta|+2n}{2|\gamma|+4|\eta|+2n}\left[1+\frac{2|\eta|}{2|\gamma|+2n}\right]<1+|\eta| \qquad \text{for all $\gamma\in\mathbb{N}^n$},
\end{align*}
and since $m$ is fixed, the second factor is uniformly bounded in $\gamma$.

Now, to show that the first factor is uniformly bounded in $\gamma$, it is enough to show that the expression inside the exponential function is uniformly bounded in $\gamma$. Indeed, we have
\begin{align*}
&-\beta\big[(2|\gamma|+2n)^{m/(m+1)}+(2|\gamma|+4|\eta|+2n)^{m/(m+1)}-2(2|\gamma|+2\eta+2n)^{m/(m+1)}\big]\\
&=\beta\big[2(2|\gamma|+2|\eta|+2n)^{m/(m+1)}-(2|\gamma|+4|\eta|+2n)^{m/(m+1)}-(2|\gamma|+2n)^{m/(m+1)}\big]\\
&\leq
\beta\big[(2|\gamma|+4|\eta|+2n)^{m/(m+1)}-(2|\gamma|+2n)^{m/(m+1)}\big]\\
&=\beta\frac{(2|\gamma|+4|\eta|+2n)^{m}-(2|\gamma|+2n)^{m}}{\sum_{j=0}^{m}(2|\gamma|+4|\eta|+2n)^{(m-j)m/(m+1)}(2|\gamma|+2n)^{jm/(m+1)}},
\end{align*}
where we used the identity 
$x^t-y^t=(x-y)\sum_{j=0}^{t-1}x^{t-1-j}y^j$, $x,y\in\mathbb{R}$, $t\in\mathbb{N}$ (with $x=(2|\gamma|+4|\eta|+2n)^{m/(m+1)}$, $y=(2|\gamma|+2n)^{m/(m+1)}$, and $t=m+1$). Since the highest power of 
$|\gamma|$ in the numerator is $m-1$ and the highest power of $|\gamma|$ in the denominator is $\frac{m^2}{m+1}$ (which is strictly bigger than $m-1$), the quotient goes to zero as $|\gamma|\rightarrow\infty$ and hence is uniformly bounded in $\gamma$.   
Also, the third factor is uniformly bounded in $\gamma$ by Stirling's formula.

It follows that, for any fixed $\eta\in\mathbb{N}_0^n$, there exists a constant $K_\eta>0$ such that
\begin{align}\label{eq30}
\|z^\gamma\|_\lambda \|z^{\gamma+2\eta}\|_\lambda
\leq K_\eta \|z^{\gamma+\eta}\|_\lambda^2
\end{align}
for all $\gamma\in\mathbb{N}_0^n$. Now, for any $q\in\mathbb{N}^n$, we define the operator $M_q$ on the holomorphic monomials by
\begin{align*}
M_q(z^\gamma)=\frac{(\gamma+q)!(\gamma+q)!}{\gamma!(\gamma+2q)!}\frac{\|z^\gamma\|_\lambda^2}{\|z^{\gamma+q}\|_\lambda^2} z^{\gamma+2q} \quad \text{for any $\gamma\in\mathbb{N}_0^n$}.
\end{align*}
We can see that
\begin{align*}
\frac{\|M_q(z^\gamma)\|_\lambda}{\|z^\gamma\|_\lambda}=\frac{(\gamma+q)!(\gamma+q)!}{\gamma!(\gamma+2q)!}\frac{\|z^\gamma\|_\lambda \|z^{\gamma+2q}\|_\lambda}{\|z^{\gamma+q}\|_\lambda^2},
\end{align*}
which is uniformly bounded in $\gamma$ by \eqref{eq30}. Since monomials form an orthogonal basis for $L_a^2(\mathbb{B}_n,\lambda)$ and $M_q$ is essentially a shift operator followed by a multiplication operator, we have that $M_q$ is a bounded operator on $L_a^2(\mathbb{B}_n,\lambda)$.

We also claim that
\begin{align}\label{eq40}
\left\langle\frac{\partial^q}{\partial z^q}M_q(h),g\right\rangle_\lambda
=\left\langle h,\frac{\partial^q}{\partial z^q}g\right\rangle_\lambda
\end{align}
for all holomorphic polynomials $h$ and $g\in L_a^2(\mathbb{B}_n,\lambda)$. To show that \eqref{eq40} holds, it is enough to show it for holomorphic monomials and the rest will follow by linearity. Let $h$ and $g$ be any two holomorphic monomials. By orthogonality of monomials and the definition of $M_q$, we can see that both sides of \eqref{eq40} are equal to zero if $\deg(g)\neq\deg(h)+q$. So, without loss of generality, $h=z^\gamma$ and $g=z^{\gamma+q}$ for some $q\in\mathbb{N}_0$. We have

\begin{align*}
\left\langle\frac{\partial^q}{\partial z^q}M_q(h),g\right\rangle_\lambda&=\left\langle\frac{\partial^q}{\partial z^q}M_q(z^\gamma),z^{\gamma+q}\right\rangle_\lambda
=\frac{(\gamma+q)!(\gamma+q)!}{\gamma!(\gamma+2q)!}\frac{\|z^\gamma\|_\lambda^2}{\|z^{\gamma+q}\|_\lambda^2} \left\langle\frac{\partial^q}{\partial z^q}z^{\gamma+2q},z^{\gamma+q}\right\rangle_\lambda\\
&=\frac{(\gamma+q)!}{\gamma!}\frac{\|z^\gamma\|_\lambda^2}{\|z^{\gamma+q}\|_\lambda^2} \left\langle z^{\gamma+q},z^{\gamma+q}\right\rangle_\lambda=\frac{(\gamma+q)!}{\gamma!}\left\langle z^\gamma,z^\gamma\right\rangle_\lambda=\left\langle z^\gamma,\frac{\partial^q}{\partial z^q}z^{\gamma+q}\right\rangle_\lambda\\
&=\left\langle h,\frac{\partial^q}{\partial z^q}g\right\rangle_\lambda,
\end{align*}
which proves our claim. Note that \eqref{eq40} is a weighted version of \cite[Lemma 4.2]{Boas1984}.

Now, to prove that $P_{\mathbb{B}_n,\lambda}$ is Sobolev regular, we need to show for a fixed index $\beta\leq k$ and $f\in W^{k,2}(\mathbb{B}_n,\lambda)$ that
\begin{align}\label{eq10}
\left\|
\frac{\partial^\beta}{\partial z^\beta}P_{\mathbb{B}_n,\lambda} f\right\|^2_\lambda
\leq \|f\|_{W^{k,2},\lambda}^2,    
\end{align}
where the constant is independent of $f$.

For $j\in\mathbb{N}$, let $S_j$ denote the truncation operator on
$L_a^2(\mathbb{B}_n,\lambda)$ defined as follows:
\begin{align*}\
S_jg(z)=\sum_{|\ell|\leq j} a_\ell z^\ell \qquad \text{for any $g(z)=\displaystyle\sum_{\ell\in\mathbb{N}_0^n} a_\ell z^\ell\in L_a^2(\mathbb{B}_n,\lambda)$}.
\end{align*}
Note that $S_j$ is a bounded operator with operator norm $1$, and $S_jg$ converges to $g$ in norm as $j\rightarrow\infty$. Therefore, to show \eqref{eq10}, it's enough to show that
\begin{align}\label{eq2}
\left\|
S_j\frac{\partial^\beta}{\partial z^\beta}P_{\mathbb{B}_n,\lambda} f\right\|^2_\lambda
\leq \|f\|_{W^{k,2},\lambda}^2,  
\end{align}
where the constant is independent of $j$ and $f$.

Let $h\in L_a^2(\mathbb{B}_n,\lambda)$ and $j\in\mathbb{N}$. Using the orthogonality of monomials, \eqref{eq40} and Lemma \ref{lemma2}, we get
\begin{align*}
\left|\left\langle h,S_j \frac{\partial^\beta}{\partial z^\beta} P_{\mathbb{B}_n,\lambda} f\right\rangle_\lambda\right|&=\left|\left\langle S_j h, \frac{\partial^\beta}{\partial z^\beta} P_{\mathbb{B}_n,\lambda} f\right\rangle_\lambda\right|
=\left|\left\langle \frac{\partial^\beta}{\partial z^\beta} M_\beta S_j h, P_{\mathbb{B}_n,\lambda}f\right\rangle_\lambda\right|
=\left|\left\langle \frac{\partial^\beta}{\partial z^\beta} M_\beta S_j h, f\right\rangle_\lambda\right|\\
&\leq \|M_\beta S_j h\|_\lambda\|f\|_{W^{k,2},\lambda}
\leq \|h\|_\lambda\|f\|_{W^{k,2},\lambda} \qquad \text{for all $f\in W^{k,2}(\mathbb{B}_n,\lambda)$},
\end{align*}
 where the constant is independent of $j$ and $f$. Therefore,
 \begin{align*}
\left\|
S_j\frac{\partial^\beta}{\partial z^\beta}P_{\mathbb{B}_n,\lambda}f\right\|_\lambda&=\sup_{\substack{h\in L_a^2(\mathbb{B}_n,\lambda) \\ \|h\|_\lambda=1}}\left|\left\langle h,S_j \frac{\partial^\beta}{\partial z^\beta} P_{\mathbb{B}_n,\lambda} f\right\rangle_\lambda\right|
\leq \|f\|_{W^{k,2},\lambda} \qquad \text{for all $f\in W^{k,2}(\mathbb{B}_n,\lambda)$}.
\end{align*}
This concludes the proof of the theorem.
\end{proof}

\begin{remark}
Consider the dimension $n=1$.
Since $\lim\limits_{r\rightarrow 1^-}\left(\frac{-1}{\left(-\log r\right)^m}+\frac{1}{1-r^2}\right)=-\infty$ for every $m\in\mathbb{N}$, we have that $\lim\limits_{r\rightarrow 1^-}\frac{e^{\frac{-1}{\left(-\log r\right)^m}}}{e^{\frac{-1}{1-r^2}}}=0$. This means that our weight functions $e^{\frac{-1}{\left(-\log r\right)^m}}$ go to zero faster near the boundary than the weight function $e^{\frac{-1}{1-r^2}}$, that was studied by Dostani\'{c} in \cite{Dos04}. In particular, this implies that the weighted Bergman spaces $L_a^2\big(\mathbb{D},e^{\frac{-1}{\left(-\log r\right)^m}}\big)$ are larger than the weighted Bergman space $L_a^2\big(\mathbb{D},e^{\frac{-1}{1-r^2}}\big)$.

\begin{figure}[h]
    \centering
    \includegraphics[width=0.3\linewidth]{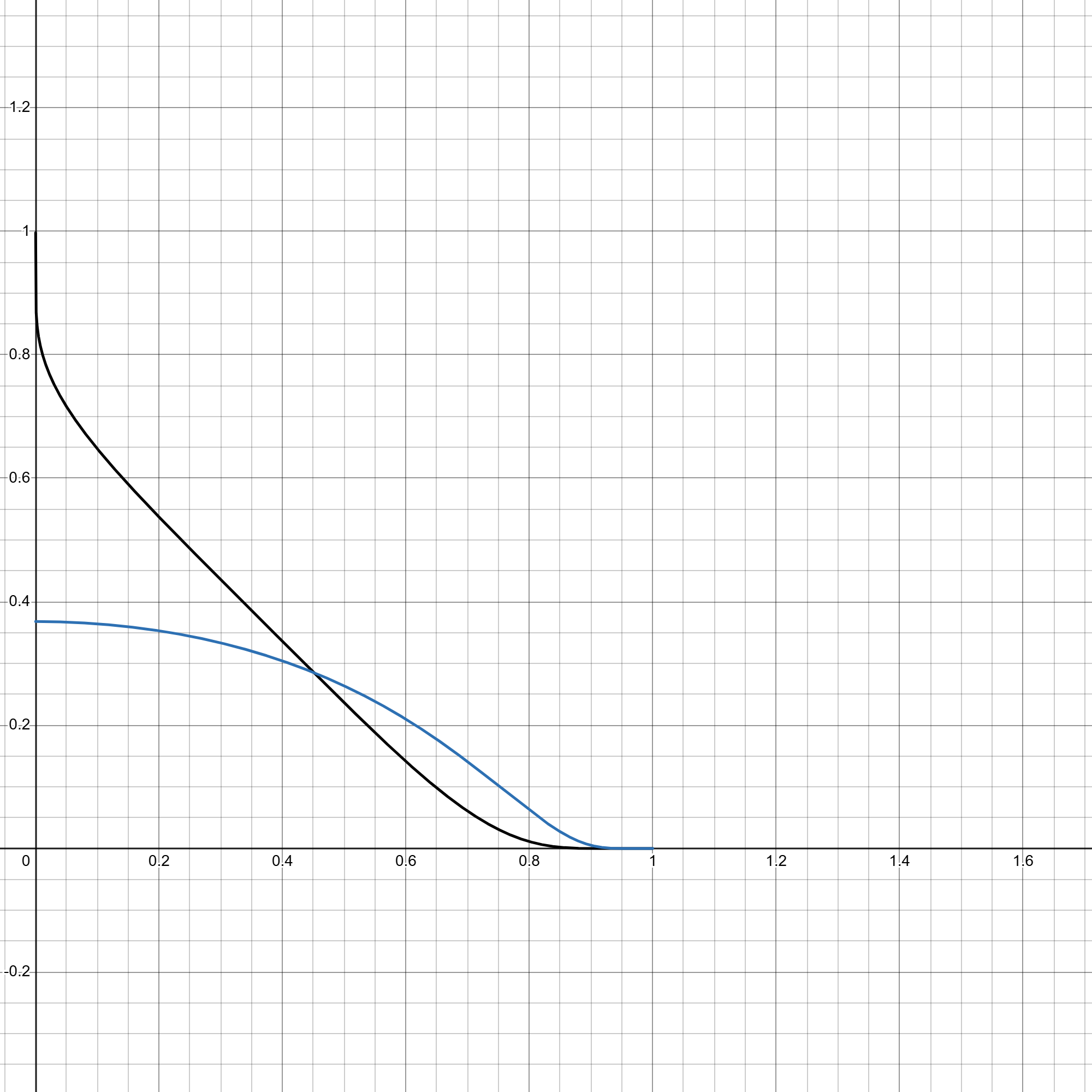}
    \caption{The graphs of the weight functions $e^{\frac{-1}{\left(-\log r\right)^m}}$ for $m=1$ (in black) and $e^{\frac{-1}{1-r^2}}$ (in blue).}
    \label{fig:placeholder}
\end{figure}

The above figure shows that the weight function $e^{\frac{1}{\log r}}$ is not smooth at the origin since the tangent line is vertical there. It also shows that the weight function $e^{\frac{1}{\log r}}$ goes to zero faster than the weight function $e^{\frac{-1}{1-r^2}}$ as $r\rightarrow 1^-$.

\end{remark}

\section{Vanishing Weights}

In this section, we will work with weights that are vanishing at the origin. Since these weights vanish exponentially at the origin, all monomials with negative powers should also belong to the corresponding Bergman space. This means we have to work with the Bergman space over the punctured unit disk $\mathbb{D}^*$.\\

The following lemma is analogous to Lemma \ref{lemma2} for the punctured unit disk $\mathbb{D}^\ast$.

\begin{lemma}\label{lemma1}
Let $\lambda(r)=e^{\frac{1}{r^m \log r}}$ for some $m\in\mathbb{N}$. Then for each $j\in\mathbb{N}$ there exists a constant $C_j$ such that

\[\left|\left\langle \frac{\partial^j}{\partial z^j}p,f  \right\rangle_\lambda\right|\leq C_j\|p\|_\lambda \|f\|_{W^{2,j},\lambda}\]

for all $f\in W^{2,j}(\mathbb{D}^\ast)$ and all polynomials $p\in L^2_a(\mathbb{D}^\ast)$.
\end{lemma}

\begin{proof}
We prove the lemma for $j=1$, and the proof for $j>1$ is similar.

Let $f\in W^{2,1}(\mathbb{D}^\ast)$ and let $p$ be a polynomial in $L^2_a(\mathbb{D}^\ast)$. Note that $p$ is a polynomial in $z$ and $\displaystyle\frac{1}{z}$.

For every $0<\epsilon<1$, we let $A_\epsilon:=\{z\in\mathbb{C}:\epsilon<|z|<1-\epsilon\}$, $\Gamma_\epsilon:=\{z\in\mathbb{C}:|z|=\epsilon\}$, and $\Gamma_{1-\epsilon}:=\{z\in\mathbb{C}:|z|=1-\epsilon\}$. Then, using Cauchy-Green's formula and the Cauchy–Schwarz inequality, we get

\begin{align}\label{lem10}
\nonumber&\left|\int_{A_\epsilon}\left(\frac{\partial}{\partial z} p(z)\right)\overline{f}(z)\lambda(z) dA(z)\right|\\\nonumber&=\bigg|-\int_{A_\epsilon}p(z)\left(\frac{\partial}{\partial z}\overline{f}(z)\right)\lambda(z) dA(z)-
\int_{A_\epsilon}p(z)\overline{f}(z)\left(\frac{\partial}{\partial z} \lambda(z)\right)dA(z)\\
\nonumber&\qquad+
\int_{A_\epsilon}\frac{\partial}{\partial z}\Big(p(z)\overline{f}(z)\lambda(z)\Big)dA(z)\bigg|\\
\nonumber&=\bigg|-\int_{A_\epsilon}p(z)\left(\frac{\partial}{\partial z}\overline{f}(z)\right)\lambda(z) dA(z)-
\int_{A_\epsilon}p(z)\overline{f}(z)\left(\frac{\partial}{\partial z} \lambda(z)\right)dA(z)\\
\nonumber&\qquad+
\int_{\Gamma_\epsilon}p(z)\overline{f}(z)\lambda(z) \;d\overline{z}
+\int_{\Gamma_{1-\epsilon}}p(z)\overline{f}(z)\lambda(z)\;d\overline{z}\bigg|\\
\nonumber&\leq\bigg|\int_{A_\epsilon}p(z)\left(\frac{\partial}{\partial z}\overline{f}(z)\right)\lambda(z) dA(z)\bigg|+\bigg|
\int_{A_\epsilon}p(z)\overline{f}(z)\left(\frac{\partial}{\partial z} \lambda(z)\right)dA(z)\bigg|\\
\nonumber&\qquad+
\bigg|\int_{\Gamma_\epsilon}p(z)\overline{f}(z)\lambda(z) \;d\overline{z}\bigg|
+\bigg|\int_{\Gamma_{1-\epsilon}}p(z)\overline{f}(z)\lambda(z)\;d\overline{z}\bigg|\\
\nonumber&\leq\|p\|_\lambda\|f\|_{W^{2,1},\lambda}+\bigg|
\int_{A_\epsilon}p(z)\overline{f}(z)\left(\frac{\partial}{\partial z} \lambda(z)\right)dA(z)\bigg|\\
&\qquad+
\bigg|\int_{\Gamma_\epsilon}p(z)\overline{f}(z)\lambda(z) \;d\overline{z}\bigg|
+\bigg|\int_{\Gamma_{1-\epsilon}}p(z)\overline{f}(z)\lambda(z)\;d\overline{z}\bigg|.
\end{align}

Observe that $\lambda(z)=e^{\varphi(z)}$, where $\varphi(z)=\varphi(r)=e^{\frac{1}{r\log r}}$, and thus
$\displaystyle\frac{\partial \lambda}{\partial z}=\lambda(z)\displaystyle\frac{\partial \varphi}{\partial z}$. Since $\varphi$ is radial, we have $\displaystyle\frac{\partial\varphi}{\partial z}=\frac{e^{-i\theta}}{2}\varphi'(r)$. So, by using the Cauchy–Schwarz inequality, we get 
\begin{align}\label{lem11}
\left|\int_{A_\epsilon}p(z)\overline{f}(z)\left(\frac{\partial}{\partial z}\lambda(z)\right) dA(z)\right|
\nonumber&=\left|\int_{A_\epsilon}p(z)\overline{f}(z)\lambda(z)\frac{\partial\varphi}{\partial z}dA(z)\right|\\
\nonumber&\leq \int_{A_\epsilon}|p(z)||f(z)|\lambda(z)\left|\frac{\partial\varphi}{\partial z}\right| dA(z)\\
\nonumber&\leq\|p\|_\lambda\left(\int_{A_\epsilon}|f(z)|^2
\left|\frac{\partial\varphi}{\partial z}\right|^2\lambda(z)dA(z)\right)^{1/2}\\
&=\frac{\|p\|_\lambda}{2}\left(\int_{A_\epsilon}|f(z)|^2
\left(\varphi'(r)\right)^2\lambda(z)dA(z)\right)^{1/2}.
\end{align}
Next, we are going to bound the integral $\int_{A_\epsilon}|f(z)|^2
\left(\varphi'(r)\right)^2\lambda(z)dA(z)$ from above.

Note that $\displaystyle\frac{\partial\varphi}{\partial \overline{z}}=\frac{e^{i\theta}}{2}\varphi'(r)$ and
$\displaystyle\frac{\partial^2\varphi}{\partial z\partial \overline{z}}=\frac{1}{4}\left(\varphi''(r)+\frac{\varphi'(r)}{r}\right)$, which implies
\begin{align*}
\frac{\partial}{\partial z}\left(\lambda(z)\frac{\partial \varphi}{\partial \overline{z}}\right)=\frac{1}{4}\lambda(z)\left(\left(\varphi'(r)\right)^2+\varphi''(r)+\frac{\varphi'(r)}{r}\right).
\end{align*}
By multiplying both sides by $f(z)\overline{f(z)}$ and integrating over $A_\epsilon$, we obtain
\begin{align*}
&\frac{1}{4}\int_{A_\epsilon}|f(z)|^2\left(\left(\varphi'(r)\right)^2+\varphi''(r)+\frac{\varphi'(r)}{r}\right)\lambda(z)dA(z)\\
&=\int_{A_\epsilon} f(z)\overline{f(z)}\;\frac{\partial}{\partial z}\left(\lambda(z)\frac{\partial \varphi}{\partial \overline{z}}\right)dA(z)\\
&=-\int_{A_\epsilon} \frac{\partial}{\partial z}\left(f(z)\overline{f(z)}\right)\lambda(z)\frac{\partial \varphi}{\partial \overline{z}}dA(z)+
\int_{A_\epsilon} \frac{\partial}{\partial z}\left(f(z)\overline{f(z)}\lambda(z)\frac{\partial \varphi}{\partial \overline{z}}\right)dA(z)\\
&=-\int_{A_\epsilon} \left(f(z)\frac{\partial \overline{f}}{\partial z}+\overline{f}(z)\frac{\partial f}{\partial z}\right)\lambda(z)\frac{\partial \varphi}{\partial \overline{z}}dA(z)
+\int_{\Gamma_\epsilon}
f(z)\overline{f(z)}\lambda(z)\frac{\partial \varphi}{\partial \overline{z}}d\overline{z}\\
&\qquad+\int_{\Gamma_{1-\epsilon}}
f(z)\overline{f(z)}\lambda(z)\frac{\partial \varphi}{\partial \overline{z}}d\overline{z}
\\
&\leq\int_{A_\epsilon}|f(z)| \left(\left|\frac{\partial f}{\partial z}\right|+\left|\frac{\partial f}{\partial \overline{z}}\right|\right)\lambda(z)\left|\frac{\partial\varphi}{\partial \overline{z}}\right|dA(z)
+\left|\int_{\Gamma_\epsilon}
f(z)\overline{f(z)}\lambda(z)\frac{\partial \varphi}{\partial \overline{z}}d\overline{z}\right|\\
&\qquad+\left|\int_{\Gamma_{1-\epsilon}}
f(z)\overline{f(z)}\lambda(z)\frac{\partial \varphi}{\partial \overline{z}}d\overline{z}\right|,
\end{align*}
where we used the fact that the left hand side is real.

Now, using the known inequality $xy\leq 5x^2+\displaystyle\frac{1}{20}y^2$ for any $x,y\in\mathbb{R}$, we get
\begin{align*}
&\frac{1}{4}\int_{A_\epsilon}|f(z)|^2\left(\left(\varphi'(r)\right)^2+\varphi''(r)+\frac{\varphi'(r)}{r}\right)\lambda(z)dA(z)\\
&\leq 5\int_{A_\epsilon} \left(\left|\frac{\partial f}{\partial z}\right|^2+\left|\frac{\partial f}{\partial \overline{z}}\right|^2\right)\lambda(z)dA(z)+\frac{1}{10}\int_{A_\epsilon}|f(z)|^2
\left|\frac{\partial \varphi}{\partial \overline{z}}\right|^2\lambda(z)
dA(z)\\
&\qquad+\left|\int_{\Gamma_\epsilon}
f(z)\overline{f(z)}\lambda(z)\frac{\partial \varphi}{\partial \overline{z}}d\overline{z}\right|+\left|\int_{\Gamma_{1-\epsilon}}
f(z)\overline{f(z)}\lambda(z)\frac{\partial \varphi}{\partial \overline{z}}d\overline{z}\right|\\
&\leq 5\|f\|_{W^{2,1},\lambda}^2+\frac{1}{40}\int_{A_\epsilon}|f(z)|^2
\left(\varphi'(r)\right)^2\lambda(z)dA(z)\\
&\qquad+\left|\int_{\Gamma_\epsilon}
f(z)\overline{f(z)}\lambda(z)\frac{\partial \varphi}{\partial \overline{z}}d\overline{z}\right|+\left|\int_{\Gamma_{1-\epsilon}}
f(z)\overline{f(z)}\lambda(z)\frac{\partial \varphi}{\partial \overline{z}}d\overline{z}\right|.
\end{align*}
Now, since $\varphi'(r)=\displaystyle\frac{-(1+\log r)}{(r\log r)^2}$ and $\varphi''(r)=\displaystyle\frac{2(\log r)^2+3\log(r)+2}{(r\log r)^3}$, we have that \\ $\displaystyle\frac{\left|\varphi''(r)+\frac{\varphi'(r)}{r}\right|}{\left(\varphi'(r)\right)^2}\rightarrow 0$ as $r\rightarrow 0^+$ and as $r\rightarrow 1^-$, and hence there exists $C>0$ such that
\[\left|\varphi''(r)+\frac{\varphi'(r)}{r}\right|\leq \frac{1}{2}\left(\varphi'(r)\right)^2+C \qquad \text{for all $r\in(0,1)$.}\]
It follows that
\begin{align}\label{lem13}
\left(\frac{1}{8}-\frac{1}{40}\right)\int_{A_\epsilon}|f(z)|^2\left(\varphi'(r)\right)^2\lambda(z)dA(z)
\nonumber&\leq 5\|f\|_{W^{2,1},\lambda}^2+\frac{C}{4}\int_{A_\epsilon}|f(z)|^2
\lambda(z)dA(z)\\
&\qquad+\left|\int_{\Gamma_\epsilon}
f(z)\overline{f(z)}\lambda(z)\frac{\partial \varphi}{\partial \overline{z}}d\overline{z}\right|+\left|\int_{\Gamma_{1-\epsilon}}
f(z)\overline{f(z)}\lambda(z)\frac{\partial \varphi}{\partial \overline{z}}d\overline{z}\right|.
\end{align}
From \eqref{lem11} and \eqref{lem13}, we get
\begin{align}\label{lem14}
\nonumber&\left|\int_{A_\epsilon}p(z)\overline{f}(z)\left(\frac{\partial}{\partial z}\lambda(z)\right) dA(z)\right|\\
\nonumber&\leq\frac{\sqrt{10}\|p\|_\lambda}{2} \Big(5+\frac{C}{4}\Big)\|f\|_{W^{2,1},\lambda}^2+\left(\left|\int_{\Gamma_\epsilon}
f(z)\overline{f(z)}\lambda(z)\frac{\partial \varphi}{\partial \overline{z}}d\overline{z}\right|+\left|\int_{\Gamma_{1-\epsilon}}
f(z)\overline{f(z)}\lambda(z)\frac{\partial \varphi}{\partial \overline{z}}d\overline{z}\right|\right)^{1/2}.\\
\end{align}
Substituting \eqref{lem14} back into \eqref{lem10} yields
\begin{align*}
\left|\int_{A_\epsilon}\left(\frac{\partial}{\partial z} p(z)\right)\overline{f}(z)\lambda(z) dA(z)\right|&\leq\|p\|_\lambda\|f\|_{W^{2,1},\lambda}+\frac{\sqrt{10}\|p\|_\lambda}{2}\Big(5+\frac{C}{4}\Big)\|f\|_{W^{2,1},\lambda}^2\\
&\qquad+\left(\left|\int_{\Gamma_\epsilon}
f(z)\overline{f(z)}\lambda(z)\frac{\partial \varphi}{\partial \overline{z}} d \overline{z}\right|+\left|\int_{\Gamma_{1-\epsilon}}
f(z)\overline{f(z)}\lambda(z)\frac{\partial \varphi}{\partial \overline{z}} d \overline{z}\right|\right)^{1/2}\\
&\qquad+
\bigg|\int_{\Gamma_\epsilon}p(z)\overline{f}(z)\lambda(z) \; d \overline{z}\bigg|
+\bigg|\int_{\Gamma_{1-\epsilon}}p(z)\overline{f}(z)\lambda(z) \; d \overline{z}\bigg|.
\end{align*}
By letting $\epsilon\rightarrow0$ and using the dominated convergence theorem (note that $\lambda(r)$ goes to zero exponentially as $r\rightarrow 0^+$ and as $r\rightarrow 1^-$), we get
\begin{align*}
\left|\int_{\mathbb{D}^*}\left(\frac{\partial}{\partial z} p(z)\right)\overline{f}(z)\lambda(z) dA(z)\right|
&\leq\left(1+\frac{\sqrt{200+10C}}{4}\right)\|p\|_\lambda\|f\|_{W^{2,1},\lambda}.
\end{align*}
This concludes the proof.
\end{proof}

The following proposition gives the asymptotic behavior of the weighted norm $\|z^n\|_\lambda$ as $n\rightarrow\infty$ for a large class of exponentially decaying weights.

\begin{proposition}\label{positive}

Suppose that $f\in C^2\big((0,1]\big)$ is a non-positive function so that $f(1)=0$ and $f'(1)>0$. Let $\lambda(r)=e^{\frac{1}{f(r)}}$ and 
\begin{align*}
\varphi(s)=\int_0^1 r^s \lambda(r) dr, \qquad s>0.  
\end{align*}
Then
\begin{align*}
\varphi(s)\sim\frac{e^\beta \sqrt{\pi}}{\sqrt[4]{\alpha}(s+1)^{3/4}} e^{\frac{-2}{\alpha}\sqrt{s+1}}\qquad\text{as $s\rightarrow\infty$},
\end{align*}
where $\alpha=f'(1)$ and $\beta=\frac{-f'(1)-f''(1)}{2(f'(1))^2}$.
As a consequence, for any fixed $\beta\in\mathbb{N}$, there exists a constant $K_\beta>0$ such that
\begin{align}
\|z^\alpha\|_{\lambda} \|z^{\alpha+2\beta}\|_{\lambda}
\leq K_\beta \|z^{\alpha+\beta}\|_{\lambda}^2
\end{align}
for all $\alpha\in\mathbb{N}$.
\end{proposition}

\begin{proof}
Define
\begin{align*}
H(\mu)=\int_0^\infty e^{\mu(-t-\frac{1}{\alpha t})}dt, \qquad \mu>0.
\end{align*}
For the function $h(t)=-t-\frac{1}{\alpha t}$ defined on $(0,\infty)$, we have that
$h'(t)=-1+\frac{1}{\alpha t^2}$ and $h''(t)=\frac{-2}{\alpha t^3}$. So, $h'(t)=0$ only at $t=1/\sqrt{\alpha}$ and $h''(1/\sqrt{\alpha})=-2\sqrt{\alpha}<0$. That is, $h(t)$ attains its maximum only at $t=1/\sqrt{\alpha}$. Therefore, by the Laplace method, we have
\begin{align*}
H(\mu)\sim \sqrt{\frac{\pi}{\sqrt{\alpha}\mu}}e^{\frac{-2}{\alpha}\mu} \qquad \text{as $\mu\rightarrow \infty$}.
\end{align*}
Next, consider the function 
\begin{align*}
G(s)=e^\beta\int_0^\infty e^{-(s+1)x-\frac{1}{\alpha x}} dx, \qquad s>0.
\end{align*}
Using the substitution $x=\frac{t}{\sqrt{s+1}}$, $G(s)$ can be rewritten as
\begin{align*}
G(s)=\frac{e^\beta}{\sqrt{s+1}}\int_0^\infty e^{\sqrt{s+1}(-t-\frac{1}{\alpha t})}dt=\frac{e^\beta}{\sqrt{s+1}}H(\sqrt{s+1}).
\end{align*}
Thus, we have
\begin{align}\label{asymp}
G(s)\sim\frac{e^\beta \sqrt{\pi}}{\sqrt[4]{\alpha}(s+1)^{3/4}} e^{\frac{-2}{\alpha}\sqrt{s+1}}\qquad\text{as $s\rightarrow\infty$}.
\end{align}
Now, we are going to show that $\varphi(s)\sim G(s)$ as $s\rightarrow\infty$, i.e., $\lim\limits_{s\rightarrow\infty}\frac{\varphi(s)}{G(s)}=1$.

Recall that $\varphi(s)=\int_0^1 r^s e^{\frac{1}{f(r)}}dr$. So, if we use the substitution $r=e^{-x}$, we can rewrite $\varphi(s)$ as
\begin{align*}
\varphi(s)=\int_0^\infty e^{-(s+1)x} e^{\frac{1}{f(e^{-x})}}dx.
\end{align*}
Therefore,
\begin{align*}
\varphi(s)-G(s)
&=\int_0^\infty e^{-(s+1)x-\frac{1}{\alpha x}}\left(e^{\frac{1}{f(e^{-x})}+\frac{1}{\alpha x}}-e^\beta\right)dx,
\end{align*}
and thus
\begin{align*}
|\varphi(s)-G(s)|
\leq\int_0^\infty e^{-(s+1)x-\frac{1}{\alpha x}}\left|
e^{\frac{1}{f(e^{-x})}+\frac{1}{\alpha x}}-e^\beta\right|dx.
\end{align*}
Now, let $\epsilon>0$. Since $f'(1)>0$, by applying L'H\^{o}pital's rule twice we have that
\begin{align*}
\lim\limits_{x\rightarrow 0^+}\left(\frac{1}{f(e^{-x})}+\frac{1}{\alpha x}\right)=\lim\limits_{r\rightarrow 1^-}\left(\frac{1}{f(r)}-\frac{1}{f'(1)\ln r}\right)=\frac{-f'(1)-f''(1)}{2(f'(1))^2}=\beta.
\end{align*}
Thus, there exists $\delta>0$ so that 
$\left|e^{\frac{1}{f(e^{-x})}+\frac{1}{\alpha x}}-e^\beta\right|<\frac{\epsilon e^\beta}{2}$ whenever $0<x<\delta$. It follows that
\begin{align*}
|\varphi(s)-G(s)|
&\leq\frac{\epsilon e^\beta}{2}\int_0^\delta e^{-(s+1)x-\frac{1}{\alpha x}}dx+\int_\delta^\infty e^{-(s+1)x}\left|
e^{\frac{1}{f(e^{-x})}}-e^{\frac{-1}{\alpha x}+\beta}\right|dx.
\end{align*}
Since $\left|e^{\frac{1}{f(e^{-x})}}-e^{\frac{-1}{\alpha x}+\beta}\right|\leq 
e^{\frac{1}{f(e^{-x})}}+e^{\frac{-1}{\alpha x}+\beta}
<1+e^\beta$ for all $x>0$, we have
\begin{align*}
\int_\delta^\infty e^{-(s+1)x}\left|e^{\frac{1}{f(e^{-x})}}-e^{\frac{-1}{\alpha x}+\beta}\right|dx\leq (e^\beta+1)\int_\delta^\infty e^{-(s+1)x} dx=(e^\beta+1)\frac{e^{-(s+1)\delta}}{(s+1)}.
\end{align*}
Therefore, we get
\begin{align*}
|\varphi(s)-G(s)|
&\leq\frac{\epsilon e^\beta}{2}\int_0^\infty e^{-(s+1)x-\frac{1}{\alpha x}}dx+(e^\beta+1)\frac{e^{-(s+1)\delta}}{(s+1)}.
\end{align*}
Hence,
\begin{align*}
\left|\frac{\varphi(s)}{G(s)}-1\right|
\leq\frac{\epsilon}{2}+(e^\beta+1)\frac{e^{-(s+1)\delta}}{(s+1)G(s)}.
\end{align*}
However,
\begin{align*}
\lim_{s\rightarrow \infty}\frac{e^{-(s+1)\delta}}{(s+1)G(s)}&=\lim_{s\rightarrow\infty}\frac{e^{-(s+1)\delta}}{\frac{e^\beta\sqrt{\pi}(s+1)^{1/4}}{\sqrt[4]{\alpha}}e^{\frac{-2}{\alpha}\sqrt{s+1}}}\cdot \lim_{s\rightarrow\infty}
\frac{\frac{e^\beta\sqrt{\pi}}{\sqrt[4]{\alpha}(s+1)^{3/4}}e^{\frac{-2}{\alpha}\sqrt{s+1}}}{G(s)}\\
&=\frac{\sqrt[4]{\alpha}}{e^\beta\sqrt{\pi}}\lim_{s\rightarrow\infty}\frac{e^{\frac{2}{\alpha}\sqrt{s+1}} }{(s+1)^{1/4}e^{(s+1)\delta}}\cdot 1\\
&=0,
\end{align*}
where we used the asymptotic behavior of $G(s)$ from \eqref{asymp} and the fact that $e^{(s+1)\delta}$ goes to infinity much faster than $e^{\frac{2}{\alpha}\sqrt{s+1}}$ as $s\rightarrow\infty$. This means there exists $s'$ such that
\begin{align*}
\frac{e^{-(s+1)\delta}}{(s+1)G(s)}<\frac{\epsilon}{2(e^\beta+1)} \qquad \text{for all $s\geq s'$}.  
\end{align*}
 Hence,
\begin{align*}
\left|\frac{\varphi(s)}{G(s)}-1\right|
<\frac{\epsilon}{2}+\frac{\epsilon}{2}=\epsilon \qquad \text{for all $s\geq s'$}.
\end{align*}
This shows that 
$\lim\limits_{s\rightarrow\infty}\frac{\varphi(s)}{G(s)}=1$, and the first claim in the proposition follows immediately from \eqref{asymp}.\\

 Now we fix $\beta\in\mathbb{N}$. Then
\begin{align*}
\left(\frac{\|z^\alpha\|_\lambda \|z^{\alpha+2\beta}\|_\lambda}{\|z^{\alpha+\beta}\|_\lambda^2}\right)^2
&\sim e^{-2/\alpha\big[\sqrt{2\alpha+2n}+\sqrt{2\alpha+4\beta+2n}-2\sqrt{2\alpha+2\beta+2}\big]}\\
&\quad \times\left(\frac{(2\alpha+2)(2\alpha+4\beta+2)}{(2\alpha+2\beta+2)^2}\right)^{-3/4} \qquad \text{as $\alpha\rightarrow \infty$}.
\end{align*}
The quantity on the right hand side is uniformly bounded in $\alpha$ by an argument similar to the one in the proof of Theorem \ref{thm1}. This proves the second claim in the proposition.  
\end{proof}

The following two propositions give the asymptotic behavior of the weighted norm $\|z^\ell\|_\lambda$ as $\
\ell\rightarrow-\infty$ for the family of weights $\lambda_m(r)=e^{\frac{1}{r^m\log r}}$, $m\in\mathbb{N}$, that vanish at the origin.

\begin{proposition}\label{laplace2}

Let $m\in\mathbb{N}$. Then

\[J(s)=\int_0^1 \left(\frac{1}{r}\right)^s e^{\frac{1}{r^m\log r}}dr\sim \left(\frac{s\log s}{e^{m^2}}\right)^{s/m} \qquad \text{as  $s\rightarrow\infty$}.\]

\begin{proof}

If we use the substitution $r=e^{-t}$, we can rewrite $J(s)$ as
\begin{align*}
J(s)=\int_0^\infty e^{(s-1)t-\frac{e^{mt}}{t}}dt.
\end{align*}

Let
\[\varphi_s(t)=(s-1)t-\frac{e^{mt}}{t}, \qquad s>1.\]
So, we have
\[\varphi_s'(t)=(s-1)-\frac{e^{mt}(mt-1)}{t^2}\]
and 
\[\varphi_s''(t)=\frac{-e^{mt}(m^2 t^2-2m t+2)}{t^3}.\]
For every $s>1$, let $t_s$ be the zero of $\varphi_s'$. Then 
\begin{align}\label{critical}
(s-1)=\frac{e^{m t_s}(m t_s-1)}{t_s^2}.
\end{align}

Since $s>1$, we must have that $t_s>1/m$.

Also, since
\[\frac{d}{dt}\left(\frac{e^{m t}(mt-1)}{t^2}\right)>0 \qquad \text{for} \quad t>1/m,\]
we have that $t_s$ gets bigger as $s$ gets bigger, which implies that $t_s\rightarrow\infty$ as $s\rightarrow \infty$.

Moreover, from \eqref{critical}, we get
\[\log(s-1)=m t_s+\log(m t_s-1)-2\log t_s
=m t_s-\log t_s +\log\left(m-\frac{1}{t_s}\right),\]
which implies that
\[\frac{m t_s-\log t_s}{s}=\frac{\log(s-1)-\log\left(m-\frac{1}{t_s}\right)}{s}.\]

This shows
\[\frac{t_s}{s}=\frac{\log(s-1)-\log\left(m-\frac{1}{t_s}\right)}{\left(m-\frac{\log t_s}{ t_s}\right)s}\rightarrow0 \qquad \text{as $s\rightarrow\infty$}.\]
Also, we have from \eqref{critical} that 
\[e^{m t_s}=\frac{(s-1)t_s^2}{m t_s-1}=\frac{s t_s^2}{m t_s-1}\left(1-\frac{1}{s}\right),\]
which implies 
\[m t_s=\log s+\log t_s +\log\frac{t_s}{m t_s-1}+\log\left(1-\frac{1}{s}\right).\]
Therefore, solving for $t_s$ above and substituting it into the second logarithm on the right hand side, we get 
\begin{align}\label{nts}
\nonumber m t_s&=\log s+\log \bigg(\frac{\log s+\log t_s+\log\frac{t_s}{m t_s-1}+\log\left(1-\frac{1}{s}\right)}{m}\bigg)+\log\frac{t_s}{m t_s-1}+\log\left(1-\frac{1}{s}\right)\\
&=\log s+\log\log s+\log \bigg(\frac{1+\frac{\log t_s}{\log s}+\frac{\log\frac{t_s}{m t_s-1}}{\log s}+\frac{\log\left(1-\frac{1}{s}\right)}{\log s}}{m}\bigg)+\log\frac{t_s}{m t_s-1}+\log\left(1-\frac{1}{s}\right).
\end{align}
Since $\displaystyle\frac{t_s}{s}\rightarrow 0$ as $s\rightarrow \infty$, we get
\begin{align*}
\log \bigg(\frac{1+\frac{\log t_s}{\log s}+\frac{\log\frac{t_s}{m t_s-1}}{\log s}+\frac{\log\left(1-\frac{1}{s}\right)}{\log s}}{m}\bigg)+\log\frac{t_s}{m t_s-1}+\log\left(1-\frac{1}{s}\right)=o(1)\\
\end{align*}
for $s$ large enough. Hence, \eqref{nts} becomes
\begin{align*}
t_s&=\frac{\log s+\log\log s}{m}+o(1)=\log(s\log s)^{1/m}+o(1).\\
\end{align*}
It follows that
\[\varphi_s(t_s)=(s-1)\big(\log(s\log s)^{1/m}+o(1)\big)-\frac{s\log s}{\log(s\log s)^{1/m}+o(1)}o(1)\sim s\log(s\log s)^{1/m}-ms \quad \text{as $s\rightarrow\infty$}\]
and similarly
\begin{align*}
\varphi_s''(t_s)&\sim -ms \quad \text{as $s\rightarrow\infty$}.
\end{align*}
This shows that, for $s$ large enough, $\varphi_s''(t_s)<0$ and hence $t_s$ is the unique maximum of $\varphi_s$. Therefore, using Lemma \ref{laplace1}, we get
\[J(s)=\int_0^\infty e^{\varphi_s(t)}dt\sim e^{\varphi_s(t_s)}\sqrt{\frac{-2\pi}{\varphi_s''(t_s)}}\sim e^{s\log(s\log s)^{1/m}-ns}\sqrt{\frac{2\pi}{ms}} \sim\left(\frac{s\log s}{e^{m^2}}\right)^{s/m} \qquad \text{as  $s\rightarrow\infty$}.\]
This concludes the proof of Proposition \ref{laplace2}.
\end{proof}

\end{proposition}

\begin{proposition}\label{negative}

For any fixed $\beta\in\mathbb{N}$, there exists a constant $K_\beta>0$ such that
\begin{align}
\|z^\alpha\|_{\lambda_m} \|z^{\alpha+2\beta}\|_{\lambda_m}
\leq K_\beta \|z^{\alpha+\beta}\|_{\lambda_m}^2
\end{align}
for all $\alpha\in\mathbb{Z}^-$.
\end{proposition}

\begin{proof}
Fix $\beta\in\mathbb{N}$. Then, using Proposition \ref{laplace2}, we have
\begin{align*}
&\left(\frac{\|z^\alpha\|_{\lambda_m} \|z^{\alpha+2\beta}\|_{\lambda_m}}{\|z^{\alpha+\beta}\|_{\lambda_m}^2}\right)^2=\left(\frac{J(-2\alpha-1) J(-2\alpha-4\beta-1)}{\big(J(-2\alpha-2\beta-1)\big)^2}\right)^2\\
&\sim\left(\frac{\Big(\big(-2\alpha-1\big)\log(-2\alpha-1)\Big)^{-2\alpha-1}\Big(\big(-2\alpha-4\beta-1\big)\log(-2\alpha-4\beta-1)\Big)^{-2\alpha-4\beta-1}}{\Big(\big(-2\alpha-2\beta-1\big)\log(-2\alpha-2\beta-1)\Big)^{2(-2\alpha-2\beta-1)}}\right)^{\frac{1}{m}}
\end{align*}
as $\alpha\rightarrow -\infty$. For convenience, we set $-2\alpha-1=\gamma$ to write
\begin{align*}
&\left(\frac{\|z^\alpha\|_{\lambda_m} \|z^{\alpha+2\beta}\|_{\lambda_m}}{\|z^{\alpha+\beta}\|_{\lambda_m}^2}\right)^2\\
&\sim\left(\frac{\Big(\gamma\log\gamma\Big)^{\gamma}  \Big((\gamma-4\beta)\log(\gamma-4\beta)\Big)^{\gamma-4\beta}}{\Big((\gamma-2\beta)\log(\gamma-2\beta)\Big)^{2(\gamma-2\beta)}}\right)^{\frac{1}{m}}\\
&=\left(\left(\frac{(\gamma-4\beta)\log(\gamma-4\beta)}{(\gamma-2\beta)\log(\gamma-2\beta)}\right)^\gamma
\left(\frac{\gamma-4\beta}{\gamma-2\beta}\right)^{-4\beta}
\left(\frac{\log(\gamma-4\beta)}{\log(\gamma-2\beta)}\right)^{-4\beta}\right)^{\frac{1}{m}}
\left(\frac{\gamma}{\gamma-2\beta}\right)^{\gamma}
\left(\frac{\log \gamma}{\log(\gamma-2\beta)}\right)^{\gamma}.
\end{align*}

We have that the first factor on the right hand side is clearly less than 1 for all $\gamma\in\mathbb{N}$.

Also, we have $\lim_{\gamma\rightarrow\infty}\left(\displaystyle\frac{\gamma-4\beta}{\gamma-2\beta}\right)^{-4\beta}=1$
and $\lim_{\gamma\rightarrow\infty}\left(\displaystyle\frac{\log(\gamma-4\beta)}{\log(\gamma-2\beta)}\right)^{-4\beta}=1$, and thus the second and third factors are uniformly bounded in $\gamma$.

Furthermore, if we set $L_1=\lim_{\gamma\rightarrow\infty}\left(\displaystyle\frac{\gamma}{\gamma-2\beta}\right)^{\gamma}$, we have by using L'H\^{o}pital's rule
\begin{align*}
\log L_1&=\lim_{\gamma\rightarrow\infty}\gamma\log\left(\frac{\gamma}{\gamma-2\beta}\right)=
\lim_{\gamma\rightarrow\infty}
\frac{2\beta\gamma^2}{\gamma(\gamma-2\beta)}=2\beta,
\end{align*}
which implies that $L_1=e^{2\beta}$. This means that the fourth factor is uniformly bounded in $\gamma$.

Finally, if we set $L_2=\lim_{\gamma\rightarrow\infty}\left(\displaystyle\frac{\log \gamma}{\log(\gamma-2\beta)}\right)^{\gamma}$, we have by using L'H\^{o}pital's rule
\begin{align*}
\log L_2&=\lim_{\gamma\rightarrow\infty}\gamma\log\left(\frac{\log \gamma}{\log(\gamma-2\beta)}\right)\\
&=\lim_{\gamma\rightarrow\infty}
\frac{\gamma^2}{(\gamma-2\beta)\log(\gamma-2\beta)}
-\frac{\gamma}{\log\gamma}\\
&=\lim_{\gamma\rightarrow\infty}
\frac{\gamma^3\log\gamma-\gamma^2(\gamma-2\beta)\log(\gamma-2\beta)}{\gamma(\gamma-2\beta)\log(\gamma-2\beta)\log\gamma}\\
&=\lim_{\gamma\rightarrow\infty}
\frac{\gamma^3\big[\log(\gamma)-\log(\gamma-2\beta)\big]}{\gamma(\gamma-2\beta)\log(\gamma-2\beta)\log(\gamma)}+\lim_{\gamma\rightarrow\infty}
\frac{2\beta\gamma^2}{\gamma(\gamma-2\beta)}\cdot\frac{1}{\log(\gamma)}\\
&=\lim_{\gamma\rightarrow\infty}
\frac{\gamma^2\big[\log(\gamma)-\big(\log\gamma+\log(1-2\beta/\gamma)\big)\big]}{(\gamma-2\beta)\log(\gamma-2\beta)\log(\gamma)}+2\beta\cdot0\\
&=-\lim_{\gamma\rightarrow\infty}
\frac{\gamma}{(\gamma-2\beta)}\cdot\frac{\log(1-2\beta/\gamma)^\gamma}{\log(\gamma-2\beta)\log(\gamma)}\\
&=-
\frac{e^{-2\beta}}{\lim\limits_{\gamma\rightarrow\infty}\log(\gamma-2\beta)\log(\gamma)}\\
&=0,
\end{align*}
which implies that $L_2=e^{0}=1$. This means the last factor is uniformly bounded in $\gamma$. 

Hence, $\left(\displaystyle\frac{\|z^\alpha\|_{\lambda_m} \|z^{\alpha+2\beta}\|_{\lambda_m}}{\|z^{\alpha+\beta}\|_{\lambda_m}^2}\right)^2$ is uniformly bounded for all $\alpha\in\mathbb{Z}^-$, and the claim in the proposition follows.

\end{proof}

Now, we have all the tools needed to prove the next theorem.
\begin{theorem}\label{thm2}
Let $m\in\mathbb{N}$ and let $\lambda(r)=e^{\frac{1}{r^m\log r}}$. Then $P_{\mathbb{D}^*,\lambda}$ maps  $W^{k,2}(\mathbb{D}^*,\lambda)$ boundedly into $W^{k,2}(\mathbb{D}^*,\lambda)$ for all $k\in\mathbb{N}_0$.
\end{theorem}

\begin{proof}

We can see that for $f(r)=r^m\log r$, we have $f(1)=0$ and $f'(1)>0$. So,  it follows from Propositions \ref{positive} and \ref{negative} that, for any fixed $p\in\mathbb{N}$, there exists a constant $K_p>0$ such that
\begin{align}\label{eq3}
\|z^\ell\|_\lambda \|z^{\ell+2p}\|_\lambda
\leq K_p \|z^{\ell+p}\|_\lambda^2 \qquad \text{for all $\ell\in\mathbb{Z}$}.
\end{align}

Now, for any $q\in\mathbb{N}$, we define the operator $M_q$ on monomials by
\begin{align*}
M_q(z^\gamma)&=\frac{(\gamma+q)(\gamma+q-1)\cdots(\gamma+1)}{(\gamma+2q)(\gamma+2q-1)\cdots(\gamma+q+1)}\cdot\frac{\|z^\gamma\|_\lambda^2}{\|z^{\gamma+q}\|_\lambda^2}z^{\gamma+2q}\quad \text{for any $\gamma\in\mathbb{Z}$}.
\end{align*}
We can see that
\begin{align*}
\frac{\|M_q(z^\gamma)\|_\lambda}{\|z^\gamma\|_\lambda}=\frac{(\gamma+q)(\gamma+q-1)\cdots(\gamma+1)}{(\gamma+2q)(\gamma+2q-1)\cdots(\gamma+q+1)}\cdot\frac{\|z^\gamma\|_\lambda \|z^{\gamma+2q}\|_\lambda}{\|z^{\gamma+q}\|_\lambda^2},
\end{align*}
which is uniformly bounded in $\gamma$ by \eqref{eq3}. Since monomials form an orthonormal basis for $L_a^2(\mathbb{D}^*,\lambda)$ and $M_q$ is essentially a shift operator followed by a multiplication operator, we get that $M_q$ is a bounded operator on $L_a^2(\mathbb{D}^*,\lambda)$.

We also claim that
\begin{align}\label{eq4}
\left\langle\frac{\partial^q}{\partial z^q}M_q(h),g\right\rangle_\lambda
=\left\langle h,\frac{\partial^q}{\partial z^q}g\right\rangle_\lambda
\end{align}
for all holomorphic polynomials $h$ and $g\in L_a^2(\mathbb{D}^*,\lambda)$. To show that \eqref{eq4} holds, it is enough to show it for monomials and the rest will follow by linearity. Let $h$ and $g$ be any two monomials. By orthogonality of monomials and the definition of $M_q$, we can see that both sides of \eqref{eq4} are zero if $\deg(g)\neq\deg(h)+q$. So, without loss of generality, $h=z^\gamma$ and $g=z^{\gamma+q}$ for some $q\in\mathbb{Z}$. Then, we have

\begin{align*}
\left\langle\frac{\partial^q}{\partial z^q}M_q(h),g\right\rangle_\lambda&=\left\langle\frac{\partial^q}{\partial z^q}M_q(z^\gamma),z^{\gamma+q}\right\rangle_\lambda\\
&=\frac{(\gamma+q)(\gamma+q-1)\cdots(\gamma+1)}{(\gamma+2q)(\gamma+2q-1)\cdots(\gamma+q+1)}\cdot\frac{\|z^\gamma\|_\lambda^2}{\|z^{\gamma+q}\|_\lambda^2} \left\langle\frac{\partial^q}{\partial z^q}z^{\gamma+2q},z^{\gamma+q}\right\rangle_\lambda\\
&=\Big[(\gamma+q)(\gamma+q-1)\cdots(\gamma+1)\Big]\frac{\|z^\gamma\|_\lambda^2}{\|z^{\gamma+q}\|_\lambda^2} \left\langle z^{\gamma+q},z^{\gamma+q}\right\rangle_\lambda\\
&=\Big[(\gamma+q)(\gamma+q-1)\cdots(\gamma+1)\Big]\left\langle z^\gamma,z^\gamma\right\rangle_\lambda\\
&=\left\langle z^\gamma,\frac{\partial^q}{\partial z^q}z^{\gamma+q}\right\rangle_\lambda\\
&=\left\langle h,\frac{\partial^q}{\partial z^q}g\right\rangle_\lambda,
\end{align*}
which proves our claim. Note that \eqref{eq4} is a weighted version of \cite[Lemma 4.2]{Boas1984}.

Now, to prove that $P_{\mathbb{D}^*,\lambda}$ is Sobolev regular, we need to show for a fixed index $\beta\leq k$ and $f\in W^{k,2}(\mathbb{D}^*,\lambda)$ that
\begin{align}\label{eq1}
\left\|
\frac{\partial^\beta}{\partial z^\beta}P_{\mathbb{D}^*,\lambda} f\right\|^2_\lambda
\leq \|f\|_{W^{k,2},\lambda}^2,    
\end{align}
where the constant is independent of $f$.

For $j\in\mathbb{N}$, let $S_j$ denote the truncation operator on
$L_a^2(\mathbb{D}^*,\lambda)$ defined as follows:
\begin{align*}\
S_jf(z)=\sum_{\ell=-j}^j a_\ell z^\ell \qquad \text{for any $f(z)=\displaystyle\sum_{\ell\in\mathbb{Z}} a_\ell z^\ell\in L_a^2(\mathbb{D}^*,\lambda)$}.
\end{align*}
Note that $S_j$ is a bounded operator with operator norm $1$, and $S_jg$ converges to $g$ in norm as $j\rightarrow\infty$. Therefore, to show \eqref{eq1}, it's enough to show that
\begin{align}\label{eq2}
\left\|
S_j\frac{\partial^\beta}{\partial z^\beta}P_{\mathbb{D}^*,\lambda} f\right\|^2_\lambda
\leq \|f\|_{W^{k,2},\lambda}^2,  
\end{align}
where the constant is independent of $j$ and $f$.

Let $h\in L_a^2(\mathbb{D}^*,\lambda)$ and $j\in\mathbb{N}$. Using the orthogonality of monomials, \eqref{eq4} and Lemma \ref{lemma1}, we get
\begin{align*}
\left|\left\langle h,S_j \frac{\partial^\beta}{\partial z^\beta} P_{\mathbb{D}^*,\lambda} f\right\rangle_\lambda\right|&=\left|\left\langle S_j h, \frac{\partial^\beta}{\partial z^\beta} P_{\mathbb{D}^*,\lambda} f\right\rangle_\lambda\right|
=\left|\left\langle \frac{\partial^\beta}{\partial z^\beta} M_\beta S_j h, P_{\mathbb{D}^*,\lambda}f\right\rangle_\lambda\right|
=\left|\left\langle \frac{\partial^\beta}{\partial z^\beta} M_\beta S_j h, f\right\rangle_\lambda\right|\\
&\leq \|M_\beta S_j h\|_\lambda\|f\|_{W^{k,2},\lambda}
\leq \|h\|_\lambda\|f\|_{W^{k,2},\lambda} \qquad \text{for all $f\in W^{k,2}(\mathbb{D}^*,\lambda)$},
\end{align*}
 where the constant is independent of $j$ and $f$. Therefore,
 \begin{align*}
\left\|
S_j\frac{\partial^\beta}{\partial z^\beta}P_{\mathbb{D}^*,\lambda} f\right\|_\lambda&=\sup_{\substack{h\in L_a^2(\mathbb{D}^*,\lambda) \\ \|h\|=1}}\left|\left\langle h,S_j \frac{\partial^\beta}{\partial z^\beta} P_{\mathbb{D}^*,\lambda} f\right\rangle_\lambda\right|
\leq \|f\|_{W^{k,2},\lambda} \qquad \text{for all $f\in W^{k,2}(\mathbb{D}^*,\lambda)$}.
\end{align*}
This concludes the proof of the theorem.    
\end{proof}

\begin{remark}

Since $\lim\limits_{r\rightarrow 1^-}\left(\frac{1}{r^m\log r}+\frac{1}{1-r^2}\right)=-\infty$ for every $m\in\mathbb{N}$, we have that $\lim\limits_{r\rightarrow 1^-}\frac{e^{\frac{1}{r^m\log r}}}{e^{\frac{-1}{1-r^2}}}=0$. This means our weight functions $e^{\frac{1}{r^m\log r}}$ go to zero faster near the boundary than the weight function $e^{\frac{-1}{1-r^2}}$ that was studied by Dostani\'{c} in \cite{Dos04}. In particular, this implies that the weighted Bergman spaces $L_a^2\big(\mathbb{D},e^{\frac{1}{r^m\log r}}\big)$ are larger than the weighted Bergman space $L_a^2\big(\mathbb{D},e^{\frac{-1}{1-r^2}}\big)$.

\begin{figure}[h]
    \centering
    \includegraphics[width=0.3\linewidth]{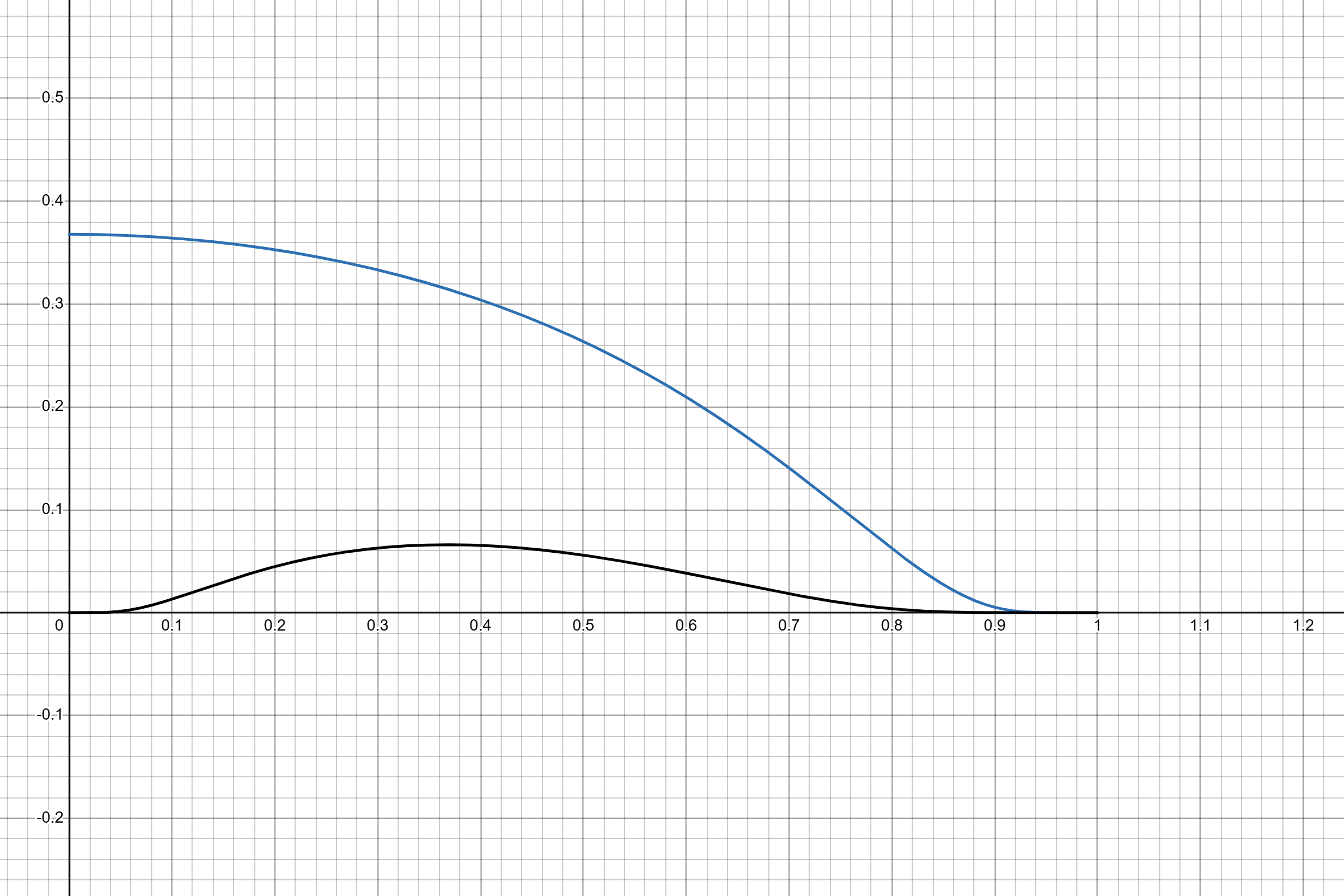}
    \caption{The graphs of the weight functions $e^{\frac{1}{r^m\log r}}$ for $m=1$ (in black) and $e^{\frac{-1}{1-r^2}}$ (in blue).}
    \label{fig:placeholder}
\end{figure}

The above figure shows that the weight function $e^{\frac{1}{r\log r}}$ goes to zero faster than the weight function $e^{\frac{-1}{1-r^2}}$ as $r\rightarrow 1^-$.

\end{remark}

\section*{Further Remarks}

Let's again consider the weight function $\lambda(r)=e^{\frac{1}{r\log r}}$. Following the inflation of the domain argument by Forelli-Rudin \cite{FR74}, we define the following Hartog's domain in $\mathbb{C}^2$: 
\begin{align*}
\Omega=\{(z,w)\in\mathbb{C}^2\; |\; z\in\mathbb{D}^*, |w|^2<\lambda(|z|)\}.
\end{align*}
We define the ordinary Bergman projection $P_\Omega:L^2(\Omega)\rightarrow L^2_a(\Omega)$ of $\Omega$ by 
\[(P_\Omega f)(z,w)=\int_\Omega B\big((z,w),(t,s)\big)f(t,s)dV(t,s),\]
where $B\big((z,w),(t,s)\big)$ is the unweighted Bergman kernel of $\Omega$.

Edholm and McNeal \cite{EMcN20} showed that the Bergman projection $P_\mathbb{H}$, on the Hartog's triangle $\mathbb{H}$, fails to be Sobolev $W^{2,k}(\mathbb{H})$ regular for every $k\in\mathbb{N}$. In light of this, we raise the following question:

\textbf{Question} Is $P_\Omega$ Sobolev $W^{2,k}(\Omega)$ regular for any $k\in\mathbb{N}$?



\begin{thebibliography}{KSZ08}


\bibitem[B84]{B84}
David E. Barrett, \emph{Irregularity of the {B}ergman projection on a smooth bounded
              domain in {${\bf C}\sp{2}$}}, Ann. of Math. (2) \textbf{119} (1984),
no.~2, 431--436.



\bibitem[B92]{B92}
David E. Barrett, \emph{Behavior of the {B}ergman projection on the {D}iederich-{F}orn\ae ss worm}, Acta Math. \textbf{168} (1992),
no.~1-2, 1--10.


\bibitem[BS12]{BarrettSahutoglu2012}
David Barrett and S\"{o}nmez \c{S}ahuto\u{g}lu, \emph{Irregularity of the {B}ergman projection on worm domains in {$\Bbb C^n$}}, Michigan Math. J. \textbf{61} (2012),
no.~1, 187--198.



\bibitem[BC00]{BC00}
Bo Berndtsson and Philippe Charpentier, \emph{A {S}obolev mapping property of the {B}ergman kernel}, Math. Z. \textbf{235} (2000),
no.~1, 1--10.



\bibitem[Boas84]{Boas1984}
Harold P. Boas, \emph{Holomorphic reproducing kernels in {R}einhardt domains}, Pacific J. Math. \textbf{112} (1984),
no.~2, 273--292.


\bibitem[BS91]{BS91}
Harold P. Boas and Emil J. Straube, \emph{Sobolev estimates for the {$\overline\partial$}-{N}eumann operator on domains in {${\bf C}^n$} admitting a defining function that is plurisubharmonic on the boundary}, Math. Z. \textbf{206} (1991),
no.~1, 81--88.



\bibitem[BLT21]{BLT21}
Jos\'e{} Bonet, Wolfgang Lusky, and Jari Taskinen, \emph{Unbounded {B}ergman projections on weighted spaces with respect to exponential weights}, Integral Equations Operator Theory \textbf{93} (2021),
no.~6, Paper No. 61, 20.




\bibitem[CDF23]{CDF23}
Hui Cao, Guan-Tie Deng, and Qian Fu, \emph{Boundedness of weighted {B}ergman projection with several complex variables}, Complex Var. Elliptic Equ. \textbf{68} (2023), no.~11, 1870--1879.





\bibitem[CZ16]{CZ16}
Debraj Chakrabarti and Yunus E. Zeytuncu, \emph{{$L^p$} mapping properties of the {B}ergman projection on the {H}artogs triangle}, Proc. Amer. Math. Soc. \textbf{144} (2016),
no.~4, 1643--1653.





\bibitem[CD06]{CD06}
Philippe Charpentier and Yves Dupain, \emph{Estimates for the {B}ergman and {S}zeg\"o{} projections for pseudoconvex domains of finite type with locally diagonalizable {L}evi form}, Publ. Mat. \textbf{50} (2006),
no.~2, 413--446.




\bibitem[CDM14]{CDM14}
P. Charpentier, Y. Dupain, and M. Mounkaila, \emph{Estimates for weighted {B}ergman projections on pseudo-convex domains of finite type in {$\Bbb{C}^n$}}, Complex Var. Elliptic Equ. \textbf{59} (2014),
no.~8, 1070--1095.



\bibitem[Ch17]{Ch17}
Liwei Chen, \emph{The {$L^p$} boundedness of the {B}ergman projection for a class of bounded {H}artogs domains}, J. Math. Anal. Appl. \textbf{448} (2017),
no.~1, 598--610.





\bibitem[CP15]{CP15}
Olivia Constantin and Jos\'e{} \'Angel Pel\'aez, \emph{Boundedness of the {B}ergman projection on {$L^p$}-spaces with exponential weights}, Bull. Sci. Math. \textbf{139} (2015),
no.~3, 245--268.





\bibitem[\v{C}Z16]{CuckovicZeytuncu2016}
\v{Z}eljko \v{C}u\v{c}kovi\'{c} and Yunus E. Zeytuncu, \emph{Mapping properties of weighted {B}ergman projection operators on {R}einhardt domains}, Proc. Amer. Math. Soc. \textbf{144} (2016),
no.~8, 3479--3491.



\bibitem[Dos04]{Dos04}
Milutin R. Dostani\'{c}, \emph{Unboundedness of the {B}ergman projections on {$L^p$} spaces with exponential weights}, Proc. Edinb. Math. Soc. (2) \textbf{47} (2004),
no.~1, 111--117.




\bibitem[EMcN20]{EMcN20}
L. D. Edholm and J. D. McNeal, \emph{Sobolev mapping of some holomorphic projections}, J. Geom. Anal. \textbf{30} (2020),
no.~2, 1293--1311.


\bibitem[E61]{E61}
M. A. Evgrafov, \emph{Asymptotic estimates and entire functions}, Russian Tracts on Advanced Mathematics and Physics, Vol. IV, Gordon and Breach Publishers, Inc., New York, 1961.


\bibitem[FR74]{FR74}
Frank Forelli and Walter Rudin, \emph{Projections on spaces of holomorphic functions in balls}, Indiana Univ. Math. J. \textbf{24} (1974/75), 593--602.


\bibitem[KP08]{KP08}
Steven G. Krantz and Marco M. Peloso, \emph{The {B}ergman kernel and projection on non-smooth worm domains}, Houston J. Math. \textbf{34} (2008), no.~3, 873--950.



\bibitem[McN94]{McN94} 
Jeffery D. McNeal, \emph{The {B}ergman projection as a singular integral operator}, J. Geom. Anal. \textbf{4} (1994),
no.~1, 91--103. 




\bibitem[McNS94]{McNS94}
J. D. McNeal and E. M. Stein, \emph{Mapping properties of the {B}ergman projection on convex
              domains of finite type}, Duke Math. J. \textbf{73} (1994),
no.~1, 177--199.





\bibitem[PS77]{PS77}
D. H. Phong and E. M. Stein, \emph{Estimates for the {B}ergman and {S}zeg\"o{} projections on
              strongly pseudo-convex domains}, Duke Math. J. \textbf{44} (1977),
no.~3, 695--704.





\bibitem[PW90]{PW90}
Zbigniew Pasternak-Winiarski, \emph{On the dependence of the reproducing kernel on the weight of integration},J. Funct. Anal. \textbf{94} (1990),
no.~1, 110--134.



\bibitem[W01]{W01}
R. Wong, \emph{Asymptotic approximations of integrals}, Classics in Applied Mathematics, vol. 34, Society for Industrial and Applied Mathematics (SIAM), Philadelphia, PA, 2001.





\bibitem[ZJ64]{ZJ64}
V. P. Zaharjuta and V. I. Judovi\v c, \emph{The general form of a linear functional in
              {$H\sb{p}\sp{\prime} $}}, Uspehi Mat. Nauk \textbf{19} (1964),
no.~2(116), 139--142.



\bibitem[Z13-1]{Z13-1}
Yunus E. Zeytuncu, \emph{{$L^p$} regularity of weighted {B}ergman projections}, Trans. Amer. Math. Soc. \textbf{365} (2013),
no.~6, 2959--2976.



\bibitem[Z13-2]{Z13-2}
Yunus E. Zeytuncu, \emph{Sobolev regularity of weighted {B}ergman projections on the unit disc}, Complex Var. Elliptic Equ. \textbf{58} (2013),
no.~3, 309--315.




\bibitem[Z17]{Z17}
Yunus E. Zeytuncu, \emph{An application of the {P}r\'ekopa-{L}eindler inequality and
              {S}obolev regularity of weighted {B}ergman projectionsc}, Acta Sci. Math. (Szeged) \textbf{83} (2017),
no.~1-2, 155--164.



\end{thebibliography}
\end{document}